\documentclass[11pt]{amsart}

\usepackage{amsmath,amssymb,amsthm,color,enumerate,comment,bm}
\usepackage[all]{xy}
\usepackage{tikz}
\usepackage{todonotes}
\usepackage{url} 
\usepackage{hyperref} 

\numberwithin{equation}{section}

\SelectTips{eu}{12}

\newtheorem{thm}{Theorem}[section]

\newtheorem{theorem}[thm]{Theorem}

\newtheorem{lemma}[thm]{Lemma}

\theoremstyle{definition}

\newtheorem{definition}[thm]{Definition}
\newtheorem{example}[thm]{Example}

\newtheorem{remark}[thm]{Remark}

\theoremstyle{remark}

\newcommand{\ZZ}{\mathbb{Z}}

\newcommand{\RR}{\mathbb{R}}
\newcommand{\CC}{\mathbb{C}}

\newcommand{\chiant}{\chi_{\mathrm{ant}}}
\newcommand{\chisym}{\chi_{\mathrm{sym}}}

\date{}

\title[Antisymmetric colorings of quadrangulated spheres]{Antisymmetric colorings of quadrangulated spheres}

\author[K. Enami]{Kengo Enami}
\address{College of Liberal Arts and Sciences,  Kitasato University, 1-15-1 Kitasato, Minami-ku, Sagamihara, Kanagawa 252-0373, Japan}
\email{enamikengo@gmail.com}

\author[T. Matsushita]{Takahiro Matsushita}
\address{Department of Mathematical Sciences, Faculty of Science, Shinshu University, Matsumoto, Nagano 390-8621, Japan}
\email{matsushita@shinshu-u.ac.jp}



\begin{document}

\baselineskip.525cm

\begin{abstract}
For a graph $G$ symmetrically embedded in the $2$-sphere $S^2$, an \emph{antisymmetric coloring} is a proper vertex coloring $c$ satisfying $c(v) \ne c(-v)$ for every vertex $v$, and the \emph{antisymmetric chromatic number} $\chi_{\mathrm{ant}}(G)$ is the minimum number of colors required. We prove the following analogue of Youngs' theorem for quadrangulations of the real projective plane. For any symmetric quadrangulation $G$ of $S^2$, $\chi_{\mathrm{ant}}(G)$ equals $4$ if the antipodal quotient graph of $G$ is bipartite and $2$ otherwise. In particular, $\chi_{\mathrm{ant}}(G)$ is never $3$. More generally, we study antisymmetric colorings for CW complexes equipped with a free involution and a quadrangulated $2$-skeleton. We obtain analogous results for higher-dimensional spheres and closed surfaces.
\end{abstract}

\maketitle

\section{Introduction}

\subsection{Antisymmetric colorings and Youngs' theorem}

Let $S^d$ be the unit $d$-sphere and $a$ its antipodal map. Suppose that a graph $G$ is symmetrically embedded in $S^d$, i.e., $a(G) = G$. An \emph{antisymmetric $n$-coloring} of $G$ is a proper $n$-coloring $c$ on $V(G)$ satisfying $c(v) \ne c(-v)$ for every vertex $v$ in $G$. We denote by $\chiant(G)$ the smallest integer $k$ such that $G$ has an antisymmetric $k$-coloring, and call it the \emph{antisymmetric chromatic number} of $G$. In this paper, we study antisymmetric colorings in the setting where $G$ carries a combinatorial structure related to quadrangulations on spheres.

For a graph $G$ symmetrically embedded in $S^2$, two related notions are symmetric colorings, which correspond to colorings of the quotient graph embedded in the real projective plane, and antipodal colorings in the sense of Zaslavsky \cite{Zaslavsky1995}.

We first consider symmetric colorings. Suppose that $G$ is symmetrically embedded in $S^2$. An $n$-coloring $c$ on $G$ is said to be \emph{symmetric} if $c(v) = c(-v)$ for every vertex $v$ in $G$. We define the \emph{symmetric chromatic number} $\chisym(G)$ to be the smallest integer $n$ for which $G$ has a symmetric $n$-coloring. Let $G/a$ denote the quotient graph of $G$ by the involution $a$. A symmetric coloring of $G$ corresponds to an ordinary coloring of $G/a$. Since $G/a$ is naturally embedded in the real projective plane $\RR P^2$, the symmetric coloring problem for $G$ is equivalent to the coloring problem for graphs embedded in $\RR P^2$.
In particular, since every loopless graph embeddable
in the real projective plane is $6$-colorable,
we have $\chi_{\mathrm{sym}}(G)\leq 6$
whenever $G/a$ has no loops.

Here we recall Youngs' classical theorem on colorings of graphs in the real projective plane \cite{Youngs1996}, which states that every quadrangulation of $\RR P^2$ is $2$- or $4$-chromatic. Let $G$ be a symmetric quadrangulation of $S^2$. Since $G$ is bipartite, the parity of the length of a walk from $v$ to $-v$ is independent of both the vertex $v \in V(G)$ and the choice of walk. We say that $G$ is \emph{even} if this length is even, and \emph{odd} otherwise.

When $G$ is even, any proper $2$-coloring of $G$ is symmetric, and hence $\chisym(G) = \chi(G/a) = 2$. On the other hand, when $G$ is odd, no $2$-coloring of $G$ is symmetric. It is then natural to ask whether $G$ admits a symmetric $3$-coloring; however, Youngs' theorem implies that no such coloring exists, and thus $\chisym(G) = \chi(G/a) = 4$.

We now consider the analogous question for antisymmetric colorings. When $G$ is odd, any proper $2$-coloring of $G$ is already an antisymmetric coloring, and hence we have $\chiant(G) = 2$. In contrast, when $G$ is even, no (proper) 2-coloring is antisymmetric. This naturally raises the question of whether an antisymmetric $3$-coloring can exist. Our main theorem implies that this never happens: $\chiant(G) = 4$ whenever $G$ is even.

\subsection{Zaslavsky's antipodal colorings}

In a different direction, Zaslavsky \cite{Zaslavsky1995} introduced the notion of \emph{antipodal coloring}. Although he studied it more generally on surfaces, we describe it here in the spherical case for simplicity. For a graph $G$ symmetrically embedded in $S^2$, a proper coloring $f \colon V(G) \to \{0, \pm 1, \pm 2, \dots\}$ is called an \emph{antipodal coloring} if $f(-v) = -f(v)$ for every vertex $v$ in $G$. The minimum cardinality of the image of such a coloring $f$ is called the \emph{antipodal chromatic number} of $G$, which we denote here by $\chi_Z(G)$. Motivated by the coloring theory of signed graphs initiated in \cite{Zaslavsky1982} (see \cite{SteffenVogel2021} for a survey), Zaslavsky showed that $\chi_Z(G) \le 5$ for every loopless graph $G$ symmetrically embedded in $S^2$.

Zaslavsky also considered \emph{zero-free antipodal colorings}, in which the color $0$ is forbidden. We denote the corresponding minimum number of colors by $\chi_Z'(G)$. Since $f(-v) = -f(v)$ implies $f(-v) \ne f(v)$ whenever $0$ is not used, every zero-free antipodal coloring can be viewed as an antisymmetric coloring. Consequently, we have $\chiant(G) \le \chi_Z'(G)$. Because Zaslavsky proved that $\chi_Z'(G) \le 6$, it follows that $\chiant(G) \le 6$ for every graph $G$ symmetrically embedded in $S^2$. Moreover, this upper bound is sharp, as witnessed by the octahedral graph $K_{2,2,2}$, for which $\chiant(K_{2,2,2}) = 6$. For quadrangulations of the sphere, however, we obtain not only a better upper bound of four but also a gap in the possible values of the antisymmetric chromatic number.

\subsection{Main results}

While our primary motivating example is the unit sphere $S^d$ equipped with the antipodal action $a$, we first formulate our result in a more general setting.

A CW complex $X$ is said to have a \emph{quadrangulated $2$-skeleton} if its $1$-skeleton $X^1$ is a simple graph and the attaching map of every $2$-cell is a graph homomorphism from the $4$-cycle (square) to $X^1$. We assume that any involution $\tau$ of $X$ is cellular, and we say that $\tau$ is \emph{free} if $\tau(\sigma) \cap \sigma = \varnothing$ for every open cell $\sigma$ of $X$.

Given a graph $G$ together with an involution $\tau$, the antisymmetric chromatic number $\chiant(G)$ is defined in the obvious way as the smallest integer $n$ for which $G$ admits a proper $n$-coloring $c$ satisfying $c(\tau(v)) \ne c(v)$ for every vertex $v$ of $G$. We then obtain the following result.

\begin{theorem} \label{theorem main}
Let $X$ be a CW complex with a quadrangulated $2$-skeleton, and let $\tau$ be a free involution of $X$. Suppose that there exists a walk $\gamma$ of even length $n$ in $X^1$ such that $\tau(\gamma(n)) = \gamma(0)$ and the integral homology class of the closed walk $(\tau \circ \gamma) \cdot \gamma$ is a torsion element in $H_1(X; \ZZ)$. Then $\chiant(X^1) \ge 4$.
\end{theorem}

Applications of Theorem~\ref{theorem main} to spaces other than spheres are discussed in Section~\ref{section main}. These include closed surfaces (Example~\ref{example closed surface}) and lens spaces (Example~\ref{example lens space}). Here, we highlight our central result for spheres.

\begin{theorem} \label{thm:main-sphere}
Let $d\ge 2$, and let $X$ be a CW complex with a quadrangulated $2$-skeleton whose underlying space is $S^d$. Suppose that the antipodal map of $S^d$ preserves the CW structure. Let $G=X^1$, and let $H$ be the graph obtained from $G$ by identifying each pair of antipodal vertices  and edges. Then
\[
\chiant(G)=
\begin{cases}
4 & \text{if $H$ is bipartite},\\
2 & \text{if $H$ is non-bipartite}.
\end{cases}
\]
\end{theorem}

In other words, when $X$ is homeomorphic to $S^d$, the antisymmetric chromatic number of $G = X^1$ is either $2$ or $4$. We make two remarks concerning this phenomenon.

First, if a CW structure $X$ on $S^d$ does not have a quadrangulated $2$-skeleton, then $\chiant(G)$ can exceed $4$. Indeed, as noted in Section~1.2, when $G$ is the octahedral graph $K_{2,2,2}$ embedded in $S^2$, we have $\chiant(G) = 6$, which matches the general upper bound of $6$ derived from Zaslavsky's zero-free antipodal colorings.

Second, the behavior is markedly different for symmetric colorings in higher dimensions. In dimension $2$, if $G$ is a symmetric quadrangulation of $S^2$, Youngs' theorem implies that $\chisym(G)$ is also either $2$ or $4$, just like $\chiant(G)$. In dimension $3$, however, this is no longer the case: a result of Kaiser et al.~\cite{Kaiseretal} shows that for every integer $n \ge 3$, there exists a regular cubical structure $Y$ on $\RR P^3$ whose $1$-skeleton $Y^1$ contains the complete graph $K_n$. Lifting $Y$ to its double cover $X$ homeomorphic to $S^3$ yields a symmetric cubical structure on $S^3$ with $\chisym(X^1) = \chi(Y^1) \ge n$. Thus, unlike $\chiant(G)$ in Theorem~\ref{thm:main-sphere}, $\chisym(X^1)$ can take arbitrarily large values.

In Section~3, we use the Borsuk--Ulam theorem to give an alternative proof for spheres $S^d$ with $d \ge 2$. This classical theorem in algebraic topology plays an important role in topological graph coloring, notably in Lov\'{a}sz's proof of the Kneser conjecture \cite{Lovasz} and in the work of Kaiser and Stehl\'{i}k \cite{KaiserStehlik2015} on quadrangulations of projective spaces. We also briefly discuss a connection to a recent result of Naserasr, Pujol, and Wang \cite{NaserasrPujolWang2026} on circular colorings of signed quadrangulations.

The rest of the paper is organized as follows. In Section~2, we prove Theorem~\ref{theorem main} and Theorem~\ref{thm:main-sphere} using a higher-dimensional generalization of Youngs' theorem due to Enami and Matsushita~\cite{EM}, and discuss applications to closed non-orientable surfaces and lens spaces. In Section~3, we present an alternative proof of Theorem~\ref{thm:main-sphere} based on the Borsuk--Ulam theorem, together with a brief remark on its connection to a result of Naserasr, Pujol, and Wang~\cite{NaserasrPujolWang2026}.

\section{Theorem~\ref{theorem main} and Theorem~\ref{thm:main-sphere}} \label{section main}

The purpose of this section is to prove Theorem~\ref{theorem main} and Theorem~\ref{thm:main-sphere}. We also discuss applications to closed surfaces and lens spaces (Examples~\ref{example closed surface} and \ref{example lens space}).

Graphs in this paper need not be simple. A \emph{graph} $G$ is a triple $(V(G), E(G), \psi_G)$ consisting of sets $V(G)$ and $E(G)$, together with a map $\psi_G \colon E(G) \to \binom{V(G)}{1} \cup \binom{V(G)}{2}$, where $\binom{V(G)}{i}$ denotes the set of subsets of $V(G)$ of cardinality $i$. Graphs are not necessarily finite. For standard terminology in graph theory and algebraic topology, we refer the reader to \cite{BM, GR, HN} and \cite{Hatcher}, respectively.

An \emph{involution} of a graph $G$ is a graph homomorphism $\tau \colon G \to G$ such that $\tau^2 = \mathrm{id}_G$. We say that an involution $\tau$ is \emph{free} if $\tau(v) \ne v$ for every $v \in V(G)$ and $\tau(e) \ne e$ for every $e \in E(G)$. Let $G/\tau$ denote the quotient graph with respect to the $\ZZ / 2$-action $\tau$ on $G$.

Given a graph $G$ with a free involution $\tau$, we define the graph $G_\tau$ as follows. For each unordered pair $\{x, \tau(x)\} \in V(G / \tau)$, we add to $G$ a new edge $e_{\{x, \tau(x)\}}$ joining $x$ and $\tau(x)$.
Clearly, $\chiant(G, \tau) = \chi(G_\tau)$. In the proof of Theorem~\ref{theorem main}, we realize $G_\tau$ as the $1$-skeleton of a suitable CW complex and apply the following recent generalization of Youngs' theorem due to Enami and Matsushita~\cite{EM}.

\begin{theorem}[{\cite[Theorem~A]{EM}}] \label{theorem EM}
Let $X$ be a CW complex such that $X^1$ is a simple graph, let $k \ge 2$ be an integer, and suppose that the attaching map of every $2$-cell of $X$ is a graph homomorphism from $C_{2i}$ to $X^1$ for some $i\leq k$. Assume that there is a closed walk $\gamma$ in $X^1$ of odd length such that the integral homology class $[\gamma]_{\ZZ}$ represented by $\gamma$ is a torsion element in $H_1(X ; \ZZ)$. Then
\[
\chi_c(X^1) \ge 2 + \frac{2}{k - 1}.
\]
\end{theorem}

To deal with non-simple graphs, we extend Theorem~2.1 as follows.

\begin{theorem} \label{theorem EM2}
Let $X$ be a CW complex, let $k \ge 2$ be an integer, and suppose that the attaching map of every $2$-cell of $X$ is a graph homomorphism from $C_{2i}$ to $X^1$ for some $i\leq k$. Assume that there is a closed walk $\gamma$ in $X^1$ of odd length such that the integral homology class $[\gamma]_{\ZZ}$ represented by $\gamma$ is a torsion element in $H_1(X ; \ZZ)$. Then
\[
\chi_c(X^1) \ge 2 + \frac{2}{k - 1}.
\]
\end{theorem}
\begin{proof}
If $X^1$ has a loop, then $\chi_c(X^1) = \infty$. Hence we may assume that $X^1$ has no self-loops.

Let $Y$ be the CW complex obtained from $X$ by identifying $1$-cells with the same endpoints, and let $\pi \colon X \to Y$ be the quotient map. Then $\chi_c(X^1) = \chi_c(Y^1)$. Moreover, $\pi_*[\gamma]_{\ZZ}$ is a torsion element in $H_1(Y; \ZZ)$. Applying Theorem~\ref{theorem EM} to $Y$ yields
\[
\chi_c(X^1) = \chi_c(Y^1) \ge 2 + \frac{2}{k-1}.\qedhere
\]
\end{proof}

In the statement of Theorem~\ref{theorem EM2}, $\chi_c(G)$ denotes the \emph{circular chromatic number} of $G$. For the precise definition and an introduction to $\chi_c(G)$, we refer the reader to \cite{EM, Zhu1, Zhu2}. All we need in this paper is that $\chi_c(G)$ is a graph invariant taking values in $[0, \infty]$ and that it refines the ordinary chromatic number in the sense that $\chi(G) = \lceil \chi_c(G) \rceil$.

Let $X$ be a CW complex and let $\tau$ be a free involution of $X$. Denote by $X/\tau$ the orbit space of $X$ and by $p \colon X \to X/\tau$ the canonical projection. A key ingredient in the proof of Theorem~\ref{theorem main} is to equip the mapping cylinder $M_p$ of $p$ with a non-standard CW structure.

\begin{definition}[{see \cite[Chapter~0]{Hatcher}}]
Let $f \colon X \to Y$ be a continuous map between topological spaces. The \emph{mapping cylinder} $M_f$ is the quotient space $((X \times [0,1]) \sqcup Y) / {\sim}$, where $(x,1) \sim f(x)$ for all $x \in X$.
\end{definition}

Theorem~\ref{theorem main} is a special case of the following more general result.

\begin{theorem} \label{theorem general}
Let $X$ be a CW complex with $1$-skeleton $X^1$, and let $k \ge 2$ be an integer. Suppose that the attaching map of every $2$-cell of $X$ is a graph homomorphism from $C_{2i}$ to $X^1$ for some $i \le k$. Let $\tau$ be a free involution of $X$, and let $\gamma$ be a walk in $X^1$ of even length $n$ such that $\gamma(0) = \tau(\gamma(n))$. Assume further that at least one of the following two conditions holds:
\begin{enumerate}[(1)]
\item The integral homology class of the concatenation $(\tau \circ \gamma) \cdot \gamma$ is a torsion element in $H_1(X ; \ZZ)$.
\item The integral homology class of $p \circ \gamma$ is a torsion element in $H_1(X/\tau ; \ZZ)$, where $p \colon X \to X/\tau$ is the canonical projection.
\end{enumerate}
Then
\[
\chi_c(X^1_\tau) \ge 2 + \frac{2}{k - 1}.
\]
\end{theorem}

Theorem~\ref{theorem main} follows immediately by applying Theorem~\ref{theorem general} with $k = 2$. Recall that $\chi(X^1_\tau) = \chiant(X^1)$.

\begin{proof}[Proof of Theorem~\ref{theorem general}]
Since (1) implies (2) (as $p_*([(\tau \circ \gamma) \cdot \gamma]_{\ZZ}) = 2[p \circ \gamma]_{\ZZ}$), we may assume that (2) holds.

We begin by equipping the mapping cylinder $M_p$ of the projection $p \colon X \to X/\tau$ with a non-standard CW structure whose $1$-skeleton is $G_\tau$, so that we can apply Theorem~\ref{theorem EM2}.

For each cell $\sigma$ of $X$, denote its characteristic map by $\Phi_\sigma \colon D^n \to X$. We define the characteristic map of the cell $\sigma \times \{0\}$ in $M_p$ by
\[
\Phi_{\sigma \times 0} \colon D^n \to M_p, \quad x \mapsto [(\Phi_\sigma(x), 0)].
\]
Next, for each pair $\alpha = \{\sigma, \tau\sigma\}$ of $n$-cells of $X$, choose one representative $\sigma \in \{\sigma, \tau\sigma\}$ and consider the characteristic map $\Phi'_{\sigma} \colon D^n \times [0, 2] \to M_p$ defined by
\[
\Phi'_{\sigma}(x, t) = \begin{cases}
[(\Phi_\sigma(x), t)] & \text{if } t \in [0, 1], \\
[(\tau (\Phi_\sigma(x)), 2 - t)] & \text{if } t \in [1, 2].
\end{cases}
\]
Let $Y$ denote the resulting CW complex with underlying space $M_p$. Then $Y^1 = G_\tau$. Moreover, the $2$-cells of $Y$ are precisely the $2$-cells of $X$ together with those corresponding to closed walks of length four of the form $v \to w \to \tau(w) \to \tau(v) \to v$, where the edges joining $v$ and $w$ and joining $\tau(w)$ and $\tau(v)$ are interchanged by $\tau$. Hence, the attaching map of every $2$-cell of $Y$ is a graph homomorphism from $C_{2i}$ to $G_\tau$ for some $i \le k$.

Let $G = X^1$, and let $\gamma$ be a walk in $G$ of even length $n$ satisfying $\tau(\gamma(n)) = \gamma(0)$. Define a closed walk $\gamma_+ \colon P_{n + 1} \to G_\tau$ in $G_\tau$ by setting $\gamma_+(i) = \gamma(i)$ for $0 \le i \le n$ and $\gamma_+(n+1) = \gamma(0)$. Since $n$ is even, $\gamma_+$ is a closed walk of odd length. It suffices to show that the integral homology class $[\gamma_+]_\ZZ$ is a torsion element in $H_1(Y; \ZZ)$. Let $r \colon M_p \to X/\tau$ be the canonical retraction. Since $r$ is a homotopy equivalence, the induced homomorphism $r_* \colon H_1(Y ; \ZZ) \to H_1(X/\tau; \ZZ)$ is an isomorphism. As continuous maps, $r \circ \gamma_+$ and $p \circ \gamma$ are homotopic. Because the homology class of a closed walk $f$ in $X/\tau$ is defined as the image of the fundamental class of $H_1(S^1; \ZZ)$ under $f_* \colon H_1(S^1; \ZZ) \to H_1(X/\tau; \ZZ)$, the homotopy invariance of homology implies that $r_*([\gamma_+]_\ZZ) = [p \circ \gamma]_\ZZ$. By condition (2), $r_*([\gamma_+]_\ZZ)$ is a torsion element in $H_1(X/\tau; \ZZ)$. Since $r_*$ is an isomorphism, it follows that $[\gamma_+]_\ZZ$ is a torsion element in $H_1(Y; \ZZ)$. Applying Theorem~\ref{theorem EM2} to $Y$, we conclude that
\[
\chi(G_\tau) \ge \chi_c(G_\tau) = \chi_c(Y^1) \ge 2 + \frac{2}{k-1}. \qedhere
\]
\end{proof}

\begin{remark}
Let $O(n)$ denote the orthogonal group of degree $n$. We identify $\ZZ/2$ with $O(1) = \{ \pm 1\}$. The projection $p \colon X \to X/\tau$ is a principal $O(1)$-bundle, and we have the associated Riemannian real line bundle $L = X \times_{O(1)} \RR \to X/\tau$. Under this identification, the mapping cylinder $M_p$ is naturally homeomorphic to the unit disk bundle of $L$, and the CW structure on $M_p$ constructed in the proof above coincides with the natural CW structure on the unit disk bundle of $L$.
\end{remark}

In the rest of this section, we present two applications of Theorem~\ref{theorem general}: one to closed surfaces and the other to lens spaces.

\begin{example} \label{example closed surface}
Let $N$ be a closed non-orientable surface. It is known that if a quadrangulation of $N$ contains an odd cycle $\gamma$ such that cutting $N$ along $\gamma$ yields an orientable surface, then the chromatic number of the quadrangulation is at least $4$ (see Archdeacon et al.~\cite{AHNNO} and Mohar--Seymour~\cite{MS}). This is an extension of Youngs' theorem to closed non-orientable surfaces. As an analogue of this result for antisymmetric colorings, we obtain the following consequence of Theorem~\ref{theorem general}.

Let $p \colon M \to N$ be the orientation double cover of $N$, and let $\tau$ be the nontrivial deck transformation of this double cover. The lift of a quadrangulation $G$ of $N$ under $p$ is a quadrangulation $H$ of $M$. Suppose that $G$ contains a one-sided even cycle $C$ such that cutting $N$ along $C$ produces an orientable surface. It is a well-known fact that the integral homology class of $C$ in $H_1(N; \ZZ)$ is a torsion element (see, for example, \cite{EM}). Lifting $C$ to a walk in $H$ connecting a vertex $v$ to $\tau(v)$ and applying Theorem~\ref{theorem general} (with $k = 2$ and condition~(2)), we conclude that $\chiant(H) \ge 4$.
\end{example}

\begin{example} \label{example lens space}
As another application of Theorem~\ref{theorem general}, we consider lens spaces. We first recall the definition of a lens space. Let $n \ge 2$ and $p \ge 2$ be integers, and let $q_1, q_2, \dots, q_n$ be integers coprime to $p$, i.e., $\gcd(p, q_i) = 1$ for every $i \in \{1, \dots, n\}$. Viewing $S^{2n-1}$ as the unit sphere in $\CC^n$, consider the action of $\ZZ / p \ZZ$ given by
\[
k \cdot (z_1, z_2, \dots, z_n) = \left( e^{2\pi i q_1 k / p} z_1, \; e^{2\pi i q_2 k / p} z_2, \; \dots, \; e^{2\pi i q_n k / p} z_n \right).
\]
The quotient space is denoted by $L(p; q_1, \dots, q_n)$ and is called a \emph{lens space}.

Assume that $q_1, \dots, q_n$ are all odd. Define the involution $\tau$ of $L(p; q_1, \cdots, q_n)$ by
\[ \tau [z_1, z_2, \dots, z_n] = \left[ e^{\pi i q_1 / p} z_1, \; e^{\pi i q_2 / p} z_2, \; \dots, \; e^{\pi i q_n / p} z_n \right].\]
Then this is a free involution on $L(p; q_1, \cdots, q_n)$ whose quotient is $L(2p; q_1, \dots, q_n)$. Since
\[ H_1(L(2p; q_1, \dots, q_n); \ZZ) \cong \ZZ / 2p\ZZ,\]
condition~(2) of Theorem~\ref{theorem general} is automatically satisfied. Consequently, for any CW structure $X$ on $L(p; q_1, \dots, q_n)$ with a quadrangulated $2$-skeleton invariant under $\tau$, if there exists a walk of even length in $X^1$ connecting some vertex $v$ to $\tau(v)$, then $\chiant(X^1) \ge 4$.

Note that such CW structures indeed exist, even as cubical structures. Specifically, starting with any triangulation of $L(2p; q_1, \dots, q_n)$, applying the standard cubical subdivision to obtain a cubical structure on $L(2p; q_1, \dots, q_n)$, and pulling it back along the double cover $L(p; q_1, \dots, q_n) \to L(2p; q_1, \dots, q_n)$, we obtain a cubical structure $X$ on $L(p; q_1, \dots, q_n)$ satisfying the desired condition (for instance, after subdividing so that $X^1$ admits an even walk between $v$ and $\tau(v)$).
\end{example}

Theorem~\ref{thm:main-sphere} follows from Theorem~\ref{theorem main} and the following lemma:

\begin{lemma}[Enami and Matsushita {\cite[Corollary~3.3]{EM}}]\label{lem:bipartite}
Let $X$ be a CW complex with a quadrangulated $2$-skeleton. If $H_1(X;\mathbb{Z}_2)=0$, then $X^1$ is bipartite.
\end{lemma}

\begin{proof}[Proof of Theorem~\ref{thm:main-sphere}]
By Lemma~\ref{lem:bipartite}, $G$ is bipartite. If $H$ is non-bipartite, lifting an odd cycle of $H$ to $G$ shows that any walk in $G$ connecting antipodal vertices has odd length. Hence, any proper $2$-coloring of $G$ is an antisymmetric coloring, which implies that $\chiant(G) = 2$.

On the other hand, suppose that $H$ is bipartite. Pulling back the bipartition of $H$ to $G$, we obtain the bipartition of $G$, from which it follows that every walk in $G$ connecting antipodal vertices has even length. Therefore, Theorem~\ref{theorem main} gives $\chiant(G) \ge 4$. Moreover, taking a proper $2$-coloring $c \colon V(G) \to \{1, 2\}$ of $G$, we have $c(v) = c(-v)$ for every $v \in V(G)$. Thus, we can define a proper $4$-coloring $c' \colon V(G) \to \{\pm 1, \pm 2\}$ satisfying $c'(\{\pm v\}) = \{\pm c(v)\}$ for every $v \in V(G)$, which is an antisymmetric coloring of $G$. Consequently, $\chiant(G) = 4$. This completes the proof of Theorem~\ref{thm:main-sphere}.
\end{proof}

\section{Alternative proof of Theorem~\ref{thm:main-sphere}}

In this section, we provide an alternative proof of Theorem~\ref{thm:main-sphere} using the Borsuk--Ulam theorem:

\begin{theorem}[Borsuk--Ulam theorem] \label{theorem BU}
Let $d$ be a positive integer and let $f \colon S^d \to \RR^d$ be a continuous map. Then there is $x \in S^d$ such that $f(x) = f(-x)$.
\end{theorem}

The Borsuk--Ulam theorem is a classical result in algebraic topology~\cite[Corollary~2B.7]{Hatcher}, and numerous applications to combinatorics, including Lov\'asz's proof of the Kneser conjecture \cite{Lovasz}, are discussed in Matou\v{s}ek's book~\cite{Matousek}.

For $d > 2$, our proof of Theorem~\ref{thm:main-sphere} also uses the following lemma.

\begin{lemma} \label{lemma cellular approximation}
Let $X$ and $Y$ be finite $\ZZ / 2$-CW complexes, and let $f \colon X \to Y$ be a $\ZZ / 2$-map. Then there exists a cellular $\ZZ / 2$-map $g \colon X \to Y$ that is homotopic to $f$.
\end{lemma}
\begin{proof}
This is a special case of the equivariant cellular approximation theorem~\cite[Chapter~I, Theorem~3.4]{May}. In this case, it can also be obtained by applying the ordinary cellular approximation theorem~\cite[Theorem~4.8]{Hatcher} inductively over the skeleta.
\end{proof}

We now prove Theorem~\ref{thm:main-sphere}.

\begin{proof}[Proof of Theorem~\ref{thm:main-sphere}]
Let $X$ be an antipodally symmetric CW structure on $S^d$ with a quadrangulated $2$-skeleton, and let $\tau$ denote the antipodal involution of $X$. Set $Q = X^1$ and $H = Q/\tau$. By Lemma~\ref{lem:bipartite}, $Q$ is bipartite. Let $A$ and $B$ be its two partite sets. By the elementary argument discussed at the end of Section~\ref{section main}, we may assume that $H$ is bipartite. It remains to show that $\chiant(Q) \ne 3$. Since $H$ is bipartite, the antipodal map of $S^d$ preserves each of $A$ and $B$.

Let $c$ be an antisymmetric $3$-coloring of $Q$. We refine the coloring $c$ by distinguishing the two partite sets. More precisely, define
\[
c'(v)=
\begin{cases}
A_i & \text{if $v\in A$ and $c(v)=i$},\\
B_i & \text{if $v\in B$ and $c(v)=i$}.
\end{cases}
\]
Since $c$ is proper, $c'$ defines a graph homomorphism from $Q$ to the 6-cycle
\[
C_6=A_1B_2A_3B_1A_2B_3A_1.
\]
We identify $C_6$ with a circle $S^1$ and extend $c'$ linearly over the edges of $Q$.

Let $F$ be a face of $Q$. Since its boundary is a closed walk of length four, its image under $c'$ is a path $P_F$ of length at most two in $C_6$. We can therefore extend the map continuously over $F$ so that the interior of $F$ is mapped into $P_F$ without its endpoints. Let $f \colon X^2 \to S^1$ be such an extension.

We claim that $f(x)\ne f(-x)$ for every $x\in X^2$. For vertices, this follows immediately from $c(v)\ne c(-v)$. Now let $uv$ be an edge of $Q$, where $u\in A$ and $v\in B$. Write $c(u)=i$, $c(v)=j$, $c(-u)=k$, and $c(-v)=\ell$. Then $c'$ maps $uv$ to the edge $A_iB_j$ of $C_6$, while its antipodal edge $(-u)(-v)$ is mapped to $A_kB_\ell$. Since $c$ is a proper coloring of $Q_\tau$, we have $i\ne k$ and $j\ne\ell$, so these are distinct edges of $C_6$. As $f$ maps the interior of each edge into the interior of its image edge, we obtain $f(x)\ne f(-x)$ for every $x$ in the interior of $uv$.

It remains to consider the interiors of faces. Let $F$ and $-F$ be a pair of antipodal faces. Suppose first that $P_F$ has length two, and let $A_i$ or $B_i$ be its central vertex. If this vertex is $A_i$, then the two vertices $x$ and $y$ of $F$ belonging to $A$ both receive color $i$. Their antipodal vertices $\tau(x)$ and $\tau(y)$ belong to $A$ and receive colors different from $i$. By the definitions of $c'$ and $f$, we conclude that $P_{-F}$ does not contain $A_i$. Hence $P_F$ and $P_{-F}$ have no common edge, and any common vertex is an endpoint of at least one of these paths. The same argument applies when the central vertex is $B_i$. If $P_F$ has length one, its endpoints are not contained in $P_{-F}$, so the same conclusion holds. By our choice of extensions over the faces, it follows that
\[
f(\operatorname{int}F)\cap
f(\operatorname{int}(-F))=\varnothing.
\]
Consequently, $f(x)\ne f(-x)$ for every $x\in X^2$.

Since $d \ge 2$, the inclusion map $S^2 \hookrightarrow S^d = X$ is a $\ZZ/2$-map. By Lemma~\ref{lemma cellular approximation}, there is a $\ZZ/2$-map $u \colon S^2 \to S^d$ such that $u(S^2) \subset X^2$. Consider $f \circ u \colon S^2 \to \RR^2$. For each $x \in S^2$, the equality $u(-x) = - u(x)$ implies that $f \circ u(x) \ne f \circ u(-x)$. However, the Borsuk--Ulam theorem asserts that every continuous map from $S^2$ to $\mathbb{R}^2$ identifies some pair of antipodal points. This is a contradiction.
Therefore, $Q_\tau$ is not 3-colorable, completing the proof. 
\end{proof}

\begin{remark}
	The two-dimensional case of Theorem~1.2 can also be deduced
	from a result of Naserasr, Pujol, and Wang
	\cite[Theorem 24]{NaserasrPujolWang2026}, provided that every
	facial boundary of $H$ is a $4$-cycle.
	They proved that an unbalanced signed quadrangulation of
	the projective plane with positive facial cycles has
	circular chromatic number at least four.

	Suppose that $H$ is bipartite and that $G$ admits an
	antisymmetric $3$-coloring $c$.
	Identify the six ordered pairs
	\[
	(1,2),\ (1,3),\ (2,3),\ (2,1),\ (3,1),\ (3,2)
	\]
	with six equally spaced points on the circle $S^1$
	in this cyclic order.
	The assignment of the point corresponding to
	$(c(v),c(-v))$ to each vertex $v$ extends to a
	continuous map $f:G\to S^1$ satisfying
	$f(-x)=-f(x)$ for every $x\in G$.
	Moreover, the endpoints of each edge of $G$ are mapped
	to distinct, nonconsecutive points among the six points.

	For each vertex $x$ of $H$, choose a lift $\tilde{x}$ in $G$.
	Define a signature $\sigma$ on $H$ by assigning a negative
	sign to an edge $xy$ if its lift starting at $\tilde{x}$
	ends at $\tilde{y}$, and a positive sign otherwise.
	Since $H$ is bipartite, a closed walk in $H$ is positive
	if and only if its lift in $G$ is closed, or equivalently,
	if and only if it is null-homotopic in the projective plane.
	Thus, $(H,\sigma)$ is unbalanced with positive facial cycles.
	By the definition of circular coloring in
	\cite{NaserasrPujolWang2026}, the assignment
	$x\mapsto f(\tilde{x})$ gives a circular $3$-coloring
	of $(H,\sigma)$, contradicting their result.
\end{remark}

\section*{Acknowledgments}
The first and second authors were supported in part by JSPS KAKENHI Grant Numbers JP23K13006 and JP23K12975, respectively.

\section*{Data availability}
No datasets were generated or analyzed in this study.

\section*{Declaration of generative AI and AI-assisted technologies in the manuscript preparation process}
During the preparation of this work, the authors used ChatGPT and Gemini to improve the language, organization, and readability of the manuscript.
The authors reviewed and edited the output as needed and take full responsibility for the content of the published article.

\end{document}